\documentclass[11pt]{article}
\usepackage[T1]{fontenc}
\usepackage{lmodern}
\usepackage[a4paper,margin=30mm]{geometry}
\usepackage{amsmath,amssymb,amsthm,booktabs}
\usepackage{graphicx}
\usepackage{xcolor,tikz}
\usepackage[hidelinks]{hyperref}
\newtheorem{theorem}{Theorem}
\newtheorem{lemma}{Lemma}
\newtheorem{proposition}{Proposition}
\newcommand{\wtd}{\mathrm{WTD}(2)}
\newcommand{\cover}{\tau(D(G))}

\begin{document}
	\title{Planar well-totally-dominated graphs with total domination number two and minimum degree at least three}
	\author{Zixuan Wang, Wei Yao\thanks{Corresponding author: W. Yao, yaowei@nuist.edu.cn}\\[3pt]
		{\small\ School of Mathematics and Statistics,}\\
		{\small Nanjing University of Information Science and Technology,}\\
		{\small Nanjing 210044, China}}
	\date{}
	
	\maketitle
	
	\begin{abstract}
		A graph is \emph{well-totally-dominated} if all its minimal total dominating sets have the same cardinality.
		Bahad{\i}r, Ekim, and G\"oz\"upek proved that every planar well-totally-dominated graph with total domination number $2$ and minimum degree at least $3$ has at most $16$ vertices. They asked whether this bound is sharp and how to characterize all such graphs. In this paper, we answer both questions. We prove that the sharp upper bound is $8$.
		More generally, let $D(G)$ be the spanning subgraph of $G$ formed by the edges whose endpoints totally dominate $G$.
		If $G$ is planar and every vertex cover of $D(G)$ has size at least $3$, then $|V(G)|\le 8$.  Using two independent exhaustive enumerations, we show that there are exactly $12$ isomorphism classes of planar well-totally-dominated graphs with total domination number $2$ and minimum degree at least $3$. We obtain the unique graph of order $8$ from a plane $K_4$ by inserting a new vertex into each face and joining it to the three boundary vertices of that face.
		\end{abstract}
	
	
	
	\section{Introduction}
	
	All graphs are finite and simple. We write $N_G(v)$ for the open neighborhood of a vertex $v$ in $G$ and $\delta(G)$ for the minimum degree of $G$.
	
	Cockayne, Dawes, and Hedetniemi~\cite{CDH} introduced total domination in 1980.
	A set $S\subseteq V(G)$ totally dominates $G$ if every vertex of $G$, including each vertex of $S$, has a neighbor in $S$.
	Equivalently, $S\cap N_G(v)\ne\emptyset$ for every $v\in V(G)$.
	For a graph $G$ without isolated vertices, the \emph{total domination number} $\gamma_t(G)$ is the least size of a total dominating set.
	
	A total dominating set is \emph{minimal} if no proper subset of it totally dominates $G$. A graph may have minimal total dominating sets of different sizes. Hartnell and Rall~\cite{HR} studied graphs in which every minimal total dominating set has minimum size. They determined which paths and cycles have this property and gave several constructions of trees with the same property. Following Bahad{\i}r, Ekim, and G\"oz\"upek~\cite{BEG}, we call a graph without isolated vertices \emph{well-totally-dominated} if all its minimal total dominating sets have the same size.
	We write $G\in\wtd$ if this common size is $2$.
	
	If $\{a,b\}$ totally dominates $G$, then $a$ and $b$ must be adjacent. We call $ab$ a \emph{dominating edge}.
	Thus $\gamma_t(G)=2$ if and only if $G$ has a dominating edge. Since every total dominating set contains a minimal one, a graph $G$ without isolated vertices belongs to $\wtd$ if and only if every total dominating set contains both endpoints of a dominating edge.
	
	Bahad{\i}r, Ekim, and G\"oz\"upek~\cite[Theorem~3.8]{BEG} characterized the triangle-free graphs in $\wtd$. They also studied how the minimum degree restricts the order of a planar graph in $\wtd$.
	Two examples illustrate the role of the hypotheses in their bound.
	
	Even for planar graphs of minimum degree three, the condition $\gamma_t(G)=2$ places no bound on the order.
	For $m\ge 5$, join a new vertex $z$ to every vertex of a cycle $C_m$.
	The resulting wheel is planar and has minimum degree three.
	The hub $z$ and any rim vertex form a total dominating set.
	The rim itself also totally dominates the wheel, but any two rim vertices together have at most four neighbors on the rim. Thus the rim contains no dominating edge, and the wheel does not belong to $\wtd$.
	
	Planar graphs in $\wtd$ can still have arbitrarily large order if we allow minimum degree two~\cite[Section~3.3]{BEG}.
	Take an edge $ab$ and join each of $m\ge 2$ independent vertices to both endpoints.
	The resulting planar graph has order $m+2$ and minimum degree $2$.
	Every total dominating set $S$ contains at least one of $a$ and $b$, say $a$, since $S$ must dominate the independent vertices. It also contains a neighbor of $a$. These two vertices totally dominate the graph because $a$ is adjacent to every other vertex.	Hence the graph belongs to $\wtd$.
	
	Bahad{\i}r, Ekim, and G\"oz\"upek~\cite[Theorem~3.15]{BEG} proved that every planar graph $G\in\wtd$ with minimum degree $\delta(G)\ge 3$ has at most $16$ vertices.
	They asked in~\cite[Problem~5.4]{BEG} whether this bound is sharp and which graphs satisfy these hypotheses.
	We prove that the maximum order is $8$ and classify all $12$ such graphs up to isomorphism.
	The following two theorems answer both questions.
	
	\begin{theorem}\label{thm:main}
		Let $G$ be a planar graph with $\delta(G)\ge 3$ and $G\in\wtd$.
		Then $|V(G)|\le 8$, and equality is attained.
	\end{theorem}
	
	\begin{theorem}\label{thm:classification}
		 Consider the planar graphs $G\in\wtd$ with $\delta(G)\ge 3$.
		\begin{enumerate}
			\renewcommand{\labelenumi}{\upshape(\theenumi)}
			\item For orders $4,5,6,7,8$, the respective numbers of isomorphism classes are $1,2,5,3,1$.
			\item The unique graph of order $8$ is obtained from a plane $K_4$ by inserting one vertex into each face and joining it to the three boundary vertices of that face.
		\end{enumerate}
	\end{theorem}
	
	Bahad{\i}r, Ekim, and G\"oz\"upek distinguished two cases according to the maximum number of pairwise disjoint dominating edges.
	Three disjoint dominating edges give the bound $8$ by contraction~\cite[Lemma~3.11]{BEG}.
	When the maximum is two, they obtained the bound $16$~\cite[Proposition~3.14]{BEG}.
	
	We consider the minimum size of a vertex set that meets every dominating edge.
	For $G\in\wtd$, this minimum equals $\delta(G)$.
	If this number is at least three, the dominating edges contain one of four small graphs.
	In Section~\ref{sec:bound} we use a spherical embedding to bound the number of vertices outside each of these graphs.
	 In fact, we show that $|V(G)|\le 8$ for every planar graph $G$ in which each vertex set meeting all dominating edges has size at least three.
	In Section~\ref{sec:census} we classify the graphs of orders $4$ through $8$ by two independent enumerations.
	
	\section{The sharp upper bound}\label{sec:bound}
	
	Let $D(G)$ be the spanning subgraph of $G$ formed by its dominating edges.
	If we remove the isolated vertices of $D(G)$, we obtain the graph $G_{de}$ studied in~\cite{BEG}, with the same matching number and vertex-cover number.
	For any graph $H$, we write $\tau(H)$ for its \emph{vertex-cover number}, the minimum size of a vertex set meeting every edge of $H$.
	
	Since every open neighborhood meets every dominating edge,  $\tau(D(G))\le\delta(G)$.
	For $G\in\wtd$, equality follows from the neighborhood characterization in~\cite[Proposition~3.2]{BEG}. We give a direct proof.
	
	\begin{lemma}\label{lem:degree-cover}
		If $G\in\wtd$, then $\tau(D(G))=\delta(G)$.
	\end{lemma}
	
	\begin{proof}
		Let $T$ be a minimum vertex cover of $D(G)$. Its complement contains no dominating edge.
		Since every total dominating set contains a minimal one and $G\in\wtd$, the complement of $T$ cannot totally dominate $G$.
		Hence $N_G(v)\subseteq T$ for some $v\in V(G)$, and $\delta(G)\le |N_G(v)|\le |T|=\tau(D(G))$. This proves the reverse inequality.
	\end{proof}
	
	The next lemma follows from the classification of $\tau$-critical graphs with vertex-cover number $3$~\cite[Figure~1]{JKL}.
	Indeed, given a graph $H$ with $\tau(H)\ge 3$, choose an edge-minimal subgraph $J\subseteq H$ with $\tau(J)\ge 3$ and discard its isolated vertices.
	For each edge $e$ of $J$, we have $3\le\tau(J)\le\tau(J-e)+1\le 3$.
	Thus $\tau(J)=3$ and $\tau(J-e)=2$ for every $e\in E(J)$.
	Hence $J$ is $\tau$-critical, that is, deleting any edge lowers its vertex-cover number.
	
	\begin{lemma}\label{lem:obstructions}
		If $\tau(H)\ge 3$, then $H$ contains one of $3K_2$, $K_3\sqcup K_2$, $K_4$, and $C_5$ as a subgraph.
		Here $\sqcup$ denotes the disjoint union.
		The subgraph need not be induced.
	\end{lemma}
	
	\begin{proof}
		If $H$ has a matching of size three, it contains $3K_2$. Assume that its matching number is at most two.
		Since $\tau(H)\ge 3$, K\H{o}nig's theorem implies that $H$ contains an odd cycle.
		Any cycle of length at least six contains three disjoint edges. Thus $H$ contains either a $5$-cycle or a triangle.
		
		If $H$ contains a $5$-cycle or a triangle disjoint from an edge, we are done. Otherwise $H$ contains a triangle and every edge meets every triangle.
		Fix a triangle $abc$ and put $S=\{a,b,c\}$.
		Each vertex of $S$ has a neighbor outside $S$, for otherwise the other two vertices would cover $H$.
		Two vertices of $S$ must share a neighbor outside $S$, since pairwise disjoint sets of outside neighbors would give a matching of size three.
		Say $a$ and $b$ share such a neighbor $w$.
		Every edge from $c$ to a vertex outside $S$ must meet the triangle $abw$, so $cw\in E(H)$.
		Thus $S\cup\{w\}$ induces a $K_4$.
	\end{proof}
	
	\begin{lemma}\label{lem:face}
		Let $G$ be embedded on the two-dimensional sphere, let $C$ be a simple cycle of length $h$, and let $\Delta$ be either of the two closed disks bounded by $C$.
		At most $h-2$ vertices in the interior of $\Delta$ have at least $3$ neighbors on $C$.
	\end{lemma}
	
	\begin{proof}
		Let $X$ consist of the vertices in the interior of $\Delta$ with at least three neighbors on $C$, and put $r=|X|$.
			Keep only the vertices of $X\cup V(C)$ and the edges between $X$ and $V(C)$.
			In the other disk, add a vertex $z$ and join it to every vertex of $C$.
			The resulting planar graph $B$ has bipartition $(X\cup\{z\},V(C))$.
			Counting edges at the vertices of $X\cup\{z\}$ and applying the planar bipartite edge bound~\cite[Proposition~6.3.3(ii)]{MN}, we obtain
			\[
			h+3r\le |E(B)|\le 2|V(B)|-4=2(r+h+1)-4.
			\]
			Hence $r\le h-2$.
	\end{proof}
	
	\begin{proposition}\label{prop:planar}
		If $G$ is planar and $\cover\ge 3$, then $|V(G)|\le 8$.
	\end{proposition}
	
	\begin{proof}
		Embed $G$ on the sphere. By Lemma~\ref{lem:obstructions}, $D(G)$ contains a subgraph $F$ isomorphic to $3K_2$, $K_3\sqcup K_2$, $K_4$, or $C_5$.
			Put $X=V(G)\setminus V(F)$ and $A_v=N_G(v)\cap V(F)$ for each $v\in V(G)$.
			Every edge of $F$ dominates $G$, so $A_v$ covers $F$. In particular, $|A_v|\ge\tau(F)=3$, even when $v\in V(F)$.
			We use the fact that a vertex in a face of an embedded subgraph can have neighbors in that subgraph only on the boundary of the face.
		
		\smallskip
		\noindent\textbf{Case 1.} $F=3K_2$.
		Following~\cite[Lemma~3.11]{BEG}, contract the three edges of $F$ to vertices $z_1,z_2,z_3$ and suppress parallel edges.
			Each $x\in X$ has a neighbor on each contracted edge, so it is now adjacent to all three $z_i$.
			Three vertices of $X$ would therefore give a $K_{3,3}$ subgraph, contrary to planarity.
			Hence $|V(G)|=6+|X|\le 8$.
		
		\smallskip
		\noindent\textbf{Case 2.} $F=K_3\sqcup K_2$.
		Write $F=T\sqcup e$, where $T$ is a triangle. Contract $e$ to a vertex $z$ and suppress parallel edges.  Call the resulting plane graph $G'$.
			Since $e$ dominates $G$, every vertex of $G'$ other than $z$ is adjacent to $z$.
			In particular, $T$ and $z$ form a $K_4$.
			Each $x\in X$ also has at least two neighbors on $T$, since $A_x$ covers $T$.
			Thus $x$ lies in one of the three faces of this $K_4$ incident with $z$ and has all three boundary vertices as neighbors.
			Lemma~\ref{lem:face} allows at most one such vertex per face. Hence $|V(G)|\le 5+3=8$.
		
		\smallskip
		\noindent\textbf{Case 3.} $F=K_4$.
		Each $x\in X$ has at least three neighbors in $F$ and hence is adjacent to all three vertices on the boundary of its face.
			By Lemma~\ref{lem:face}, each of the four faces contains at most one vertex of $X$. Thus $|V(G)|\le 4+4=8$.
		
		\smallskip
		\noindent\textbf{Case 4.} $F=C_5$.
		Label the vertices of $F$ cyclically by $0,1,2,3,4$ and put $H=G[V(F)]$.
		Since $\deg_H(v)=|A_v|\ge 3$ for every $v\in V(F)$, the edges missing from $H$ form a matching of diagonals of $F$.
		The five diagonals form the cycle $(0,2,4,1,3,0)$, so we can extend this matching, if necessary, to a matching $M$ of size two. Rotate the labels so that $4$ is the unmatched vertex. The remaining diagonals form the path $(2,0,3,1)$, whose only perfect matching is $M=\{02,13\}$.
		
		Now $W=K_5-M\subseteq H$ is the wheel with hub $4$ and rim $(0,1,2,3,0)$.
		The four spokes divide one side of the rim into four triangles. The other side is a quadrilateral face of $W$.
		If $x\in X$ lies in a face $f$ of $W$, then $A_x\subseteq V(\partial f)$, so the boundary vertices of $f$ must cover $F$.
		
		\emph{Triangular faces.}
		The boundaries $014,234,304$ miss the cycle edges $23,01,12$, respectively.
		Only $124$ remains.
		For $x$ in that face, $A_x=\{1,2,4\}$ since $|A_x|\ge 3$.
		By Lemma~\ref{lem:face}, there is at most one such $x$.
		
		\emph{Quadrilateral face.}
		Here $4\notin A_x$.
		Since $A_x$ covers the cycle edges $40,34,12$, we obtain
		\[
		\{0,3\}\subseteq A_x,\quad A_x\cap\{1,2\}\ne\emptyset.
		\]
		If two distinct vertices $x,y\in X$ lie in this face, contract $12$ to a vertex $w$.
		Each of $x,y,4$ is now adjacent to all of $0,3,w$, giving a $K_{3,3}$ subgraph.
		This contradicts planarity. Thus at most one vertex of $X$ lies in the quadrilateral face, and $|V(G)|\le 5+1+1=7$.
	\end{proof}
	
\begin{figure}[htbp]
		\centering
		\begin{tikzpicture}[x=0.8cm,y=0.8cm,
			original/.style={circle,fill=black,inner sep=2pt},
			added/.style={circle,draw=black,fill=white,inner sep=2pt}]
			\coordinate (a) at (-2.6,0);
			\coordinate (b) at (2.6,0);
			\coordinate (c) at (0,2.7);
			\coordinate (d) at (0,1.15);
			\coordinate (e) at (0,3.8);
			\coordinate (f) at (0,0.43);
			\coordinate (g) at (-1.12,1.24);
			\coordinate (h) at (1.12,1.24);
			\foreach \u/\v in {a/b,a/c,a/d,b/c,b/d,c/d,e/a,e/b,e/c,f/a,f/b,f/d,g/a,g/c,g/d,h/b,h/c,h/d}
			\draw (\u)--(\v);
			\foreach \u in {a,b,c,d} \node[original] at (\u) {};
			\foreach \u in {e,f,g,h} \node[added] at (\u) {};
		\end{tikzpicture}
		\caption{The extremal graph $G_*$.
			The solid vertices induce $K_4$, and each hollow vertex is joined to the three vertices on the boundary of its face.}
		\label{fig:extremal}
	\end{figure}
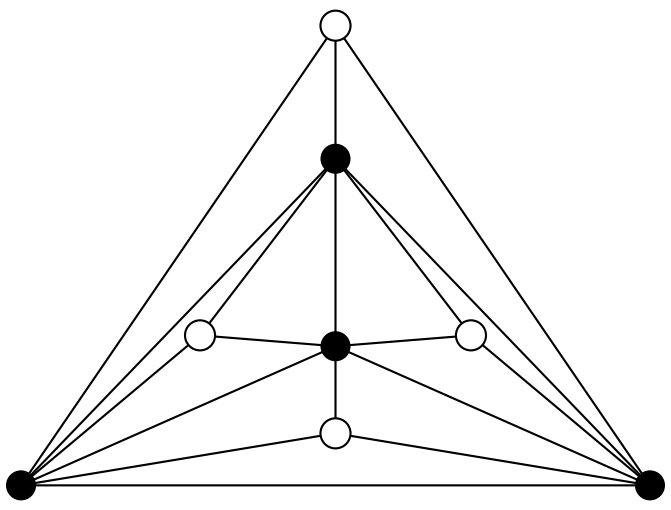

	\begin{proof}[Proof of Theorem~\ref{thm:main}]
		Lemma~\ref{lem:degree-cover} gives $\cover=\delta(G)\ge 3$, so Proposition~\ref{prop:planar} gives the upper bound.
			We construct a graph that attains it.
		Let $U$ be the vertex set of a spherical $K_4$.
		For each $u\in U$, insert a vertex $p_u$ into the face opposite $u$ and join it to the three boundary vertices.
		The resulting planar graph $G_*$ (Figure~\ref{fig:extremal}) satisfies
		\[
		|V(G_*)|=8,\quad \delta(G_*)=3,\quad
		N_{G_*}(p_u)=U\setminus\{u\}\quad(u\in U).
		\]
		A total dominating set $S$ must contain at least two vertices of $U$.
		Otherwise $S\cap U\subseteq\{u\}$ for some $u\in U$, and $p_u$ has no neighbor in $S$.
		Conversely, every pair of vertices of $U$ meets $U\setminus\{u\}$ for each $u\in U$ and hence dominates both $u$ and $p_u$. Thus the six pairs in $U$ are precisely the minimal total dominating sets of $G_*$, so $G_*\in\wtd$.
	\end{proof}
	
	The dominating edges of $G_*$ form a $K_4$ on $U$. Thus $D(G_*)\cong K_4\sqcup 4K_1$ has matching number two and vertex-cover number three.
		
	In Case~3 of Proposition~\ref{prop:planar}, equality forces one vertex in each face of the $K_4$, adjacent to all three boundary vertices. These edges and the edges of the $K_4$ account for $6+4\cdot 3=18$ edges, the maximum for a planar graph of order $8$. Hence $G\cong G_*$. For graphs in $\wtd$ with $\delta(G)\ge 3$, the enumeration in Section~\ref{sec:census} rules out equality in Cases~1 and~2.
	Thus $G_*$ is the unique extremal graph in this class up to isomorphism.

	The hypothesis of Proposition~\ref{prop:planar} alone does not imply uniqueness.
	To see this, form $G$ from a triangular prism by adding a vertex in each triangular face and joining it to the three corners of that face.
	The three edges joining corresponding corners are disjoint dominating edges, so $\cover\ge 3$.
	Yet $G$ has eight vertices and only fifteen edges.
	Let $x,y$ be the new vertices and choose nonadjacent vertices $a,b$, one from each triangle.
	Then $\{x,y,a,b\}$ totally dominates $G$ and induces two disjoint edges.
	Deleting any vertex of this set leaves its partner without a neighbor in the set, so the set is minimal and $G\notin\wtd$.
	
	\section{Complete enumeration}\label{sec:census}
	
	Every graph in $\wtd$ has a dominating edge $ab$. Since every vertex has a neighbor in $\{a,b\}$, the graph is connected.
	The degree condition and Theorem~\ref{thm:main} leave only the orders $4\le n\le 8$.
		
	We enumerate the graphs in two ways. First, we generate simple triangulations of the sphere and examine their spanning subgraphs. This suffices because we can extend any simple planar graph on at least four vertices to a maximal simple planar graph on the same vertex set by adding edges. Every such maximal graph triangulates the sphere.
	Second, we generate connected planar graphs by adding one vertex at a time and use a different test for membership in $\wtd$.
		
	For the first enumeration, we recall the classical construction of sphere triangulations by the expansions $E_3,E_4,E_5$~\cite[Section~1.2, Figure~4]{BM}.
	We include the proof to show that the search is complete.
	
	\begin{proposition}\label{lem:triangulations}
	Let $T$ be a simple sphere triangulation on $n\ge 4$ vertices.
	Then there exists a sequence $T_4,\cdots,T_n$ of simple sphere triangulations with $T_4\cong K_4$ and $T_n=T$ such that, for each $4\le i<n$, we obtain $T_{i+1}$ from $T_i$ by the following operations: choose a triangulated disk with 1, 2 or 3 faces and no interior vertices, delete its interior edges, place a new vertex inside the disk, and join it to every boundary vertex.
	\end{proposition}
	
	\begin{proof}
		We induct on the order $n$ of a simple sphere triangulation $T$.
		Euler's formula gives $|E(T)|=3n-6$, so $T\cong K_4$ when $n=4$.
		In this case, take $T_4=T$. Suppose $n>4$. Since $T$ has minimum degree at least three and average degree $6-12/n<6$, some vertex $v$ has degree $d\in\{3,4,5\}$.
		Its neighbors in cyclic order form a simple cycle $C$. Deleting $v$ leaves a face bounded by $C$.
			
		We triangulate this face without adding vertices or duplicating edges.
		In any remaining polygon with at least four sides, choose four boundary vertices $a,b,c,d'$ in cyclic order.
		If both $ac$ and $bd'$ already existed, they would lie in the complementary disk and cross, since their endpoints alternate. Draw a missing diagonal inside the polygon and repeat until all faces are triangles.
			
		The new diagonals divide the original $d$-gon into $d-2$ triangles.
		Let $T_{n-1}$ denote the resulting triangulation of order $n-1$.
		By induction, there is a sequence $T_4,\cdots,T_{n-1}$ with the required properties.
		One operation on the disk formed by these $d-2\in\{1,2,3\}$ triangles restores $T$.
		Taking $T_n=T$ completes the sequence.
	\end{proof}
	
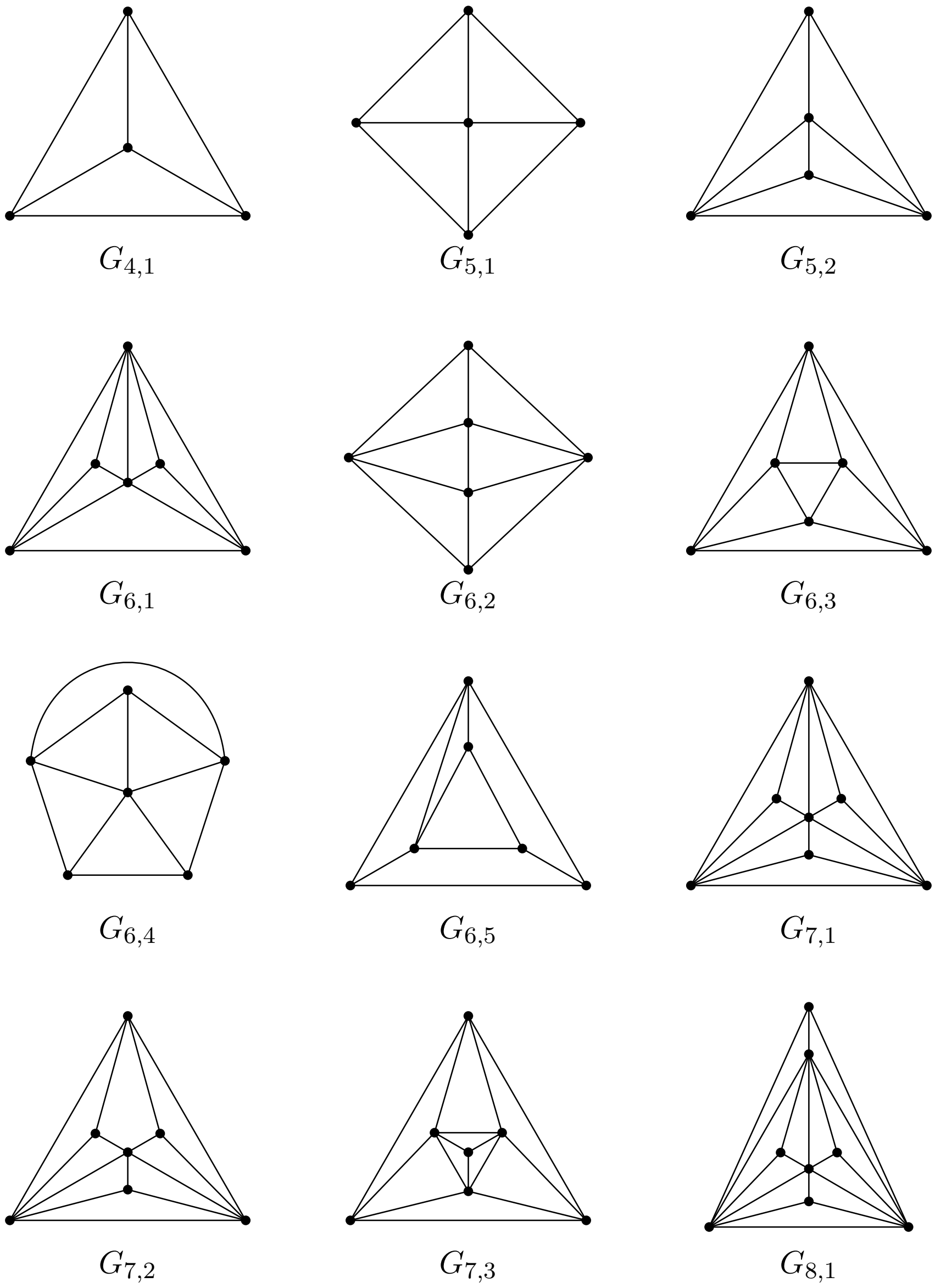
\begin{figure}[!ht]
			\centering
			% Planar drawings reconstructed from the graph6 strings in Table 2.
		\begin{tikzpicture}[x=1cm,y=1cm,line width=.48pt,line join=round,line cap=round]
			\def\GraphDot{1.65pt}
			\path[use as bounding box] (-1.9,-14.14) rectangle (10.1,1.56);
			
			% G_4,1 : Tetrahedron
			\begin{scope}[shift={(0,-0)}]
				\coordinate (A) at (0,1.34);
				\coordinate (B) at (-1.42,-1.12);
				\coordinate (C) at (1.42,-1.12);
				\coordinate (D) at (0,-.30);
				\draw (A) -- (B) -- (C) -- (A);
				\draw (A) -- (D) -- (B);
				\draw (D) -- (C);
				\foreach \v in {A,B,C,D} \fill (\v) circle[radius=\GraphDot];
				\node at (0,-1.68) {$G_{4,1 }$};
			\end{scope}
			
			% G_5,1 : Square wheel
			\begin{scope}[shift={(4.1,-0)}]
				\coordinate (A) at (90:1.35);
				\coordinate (B) at (180:1.35);
				\coordinate (C) at (270:1.35);
				\coordinate (D) at (0:1.35);
				\coordinate (E) at (0,0);
				\draw (A) -- (B) -- (C) -- (D) -- (A);
				\draw (A) -- (E) -- (C);
				\draw (B) -- (E) -- (D);
				\foreach \v in {A,B,C,D,E} \fill (\v) circle[radius=\GraphDot];
				\node at (0,-1.68) {$G_{5,1 }$};
			\end{scope}
			
			% G_5,2 : One subdivided face
			\begin{scope}[shift={(8.2,-0)}]
				\coordinate (A) at (0,1.34);
				\coordinate (B) at (-1.42,-1.12);
				\coordinate (C) at (1.42,-1.12);
				\coordinate (D) at (0,.06);
				\coordinate (E) at (0,-.63);
				\draw (A) -- (B) -- (C) -- (A);
				\draw (A) -- (D) -- (B);
				\draw (D) -- (C);
				\draw (B) -- (E) -- (C);
				\draw (E) -- (D);
				\foreach \v in {A,B,C,D,E} \fill (\v) circle[radius=\GraphDot];
				\node at (0,-1.68) {$G_{5,2 }$};
			\end{scope}
			
			% G_6,1 : Two subdivided faces
			\begin{scope}[shift={(0,-4.03)}]
				\coordinate (A) at (0,1.34);
				\coordinate (B) at (-1.42,-1.12);
				\coordinate (C) at (1.42,-1.12);
				\coordinate (D) at (0,-.30);
				\coordinate (E) at (-.39,-.075);
				\coordinate (F) at (.39,-.075);
				\draw (A) -- (B) -- (C) -- (A);
				\draw (A) -- (D) -- (B);
				\draw (D) -- (C);
				\draw (A) -- (E) -- (B);
				\draw (E) -- (D);
				\draw (A) -- (F) -- (C);
				\draw (F) -- (D);
				\foreach \v in {A,B,C,D,E,F} \fill (\v) circle[radius=\GraphDot];
				\node at (0,-1.68) {$G_{6,1 }$};
			\end{scope}
			
			% G_6,2 : Octahedron minus one edge
			\begin{scope}[shift={(4.1,-4.03)}]
				\coordinate (A) at (0,1.35);
				\coordinate (B) at (-1.44,0);
				\coordinate (C) at (0,-1.35);
				\coordinate (D) at (1.44,0);
				\coordinate (E) at (0,.42);
				\coordinate (F) at (0,-.42);
				\draw (A) -- (B) -- (C) -- (D) -- (A);
				\draw (A) -- (E) -- (B);
				\draw (E) -- (D);
				\draw (B) -- (F) -- (C);
				\draw (F) -- (D);
				\draw (E) -- (F);
				\foreach \v in {A,B,C,D,E,F} \fill (\v) circle[radius=\GraphDot];
				\node at (0,-1.68) {$G_{6,2 }$};
			\end{scope}
			
			% G_6,3 : Octahedron
			\begin{scope}[shift={(8.2,-4.03)}]
				\coordinate (A) at (0,1.34);
				\coordinate (B) at (-1.42,-1.12);
				\coordinate (C) at (1.42,-1.12);
				\coordinate (D) at (-.407,-.065);
				\coordinate (E) at (.407,-.065);
				\coordinate (F) at (0,-.77);
				\draw (A) -- (B) -- (C) -- (A);
				\draw (D) -- (E) -- (F) -- (D);
				\draw (D) -- (A) -- (E);
				\draw (B) -- (D);
				\draw (B) -- (F);
				\draw (C) -- (E);
				\draw (C) -- (F);
				\foreach \v in {A,B,C,D,E,F} \fill (\v) circle[radius=\GraphDot];
				\node at (0,-1.68) {$G_{6,3 }$};
			\end{scope}
			
			% G_6,4 : Pentagonal wheel with an exterior chord
			\begin{scope}[shift={(0,-8.06)}]
				\coordinate (A) at (90:1.23);
				\coordinate (B) at (162:1.23);
				\coordinate (C) at (234:1.23);
				\coordinate (D) at (306:1.23);
				\coordinate (E) at (18:1.23);
				\coordinate (F) at (0,0);
				\draw (A) -- (B) -- (C) -- (D) -- (E) -- (A);
				\draw (A) -- (F) -- (B);
				\draw (C) -- (F) -- (D);
				\draw (E) -- (F);
				\draw (B) .. controls (-1.02,1.96) and (1.02,1.96) .. (E);
				\foreach \v in {A,B,C,D,E,F} \fill (\v) circle[radius=\GraphDot];
				\node at (0,-1.68) {$G_{6,4 }$};
			\end{scope}
			
			% G_6,5 : Triangular prism with a diagonal
			\begin{scope}[shift={(4.1,-8.06)}]
				\coordinate (A) at (0,1.34);
				\coordinate (B) at (-1.42,-1.12);
				\coordinate (C) at (1.42,-1.12);
				\coordinate (D) at (0,.55);
				\coordinate (E) at (-.65,-.675);
				\coordinate (F) at (.65,-.675);
				\draw (A) -- (B) -- (C) -- (A);
				\draw (D) -- (E) -- (F) -- (D);
				\draw (A) -- (D);
				\draw (B) -- (E);
				\draw (C) -- (F);
				\draw (A) -- (E);
				\foreach \v in {A,B,C,D,E,F} \fill (\v) circle[radius=\GraphDot];
				\node at (0,-1.68) {$G_{6,5 }$};
			\end{scope}
			
			% G_7,1 : Three subdivided faces
			\begin{scope}[shift={(8.2,-8.06)}]
				\coordinate (A) at (0,1.34);
				\coordinate (B) at (-1.42,-1.12);
				\coordinate (C) at (1.42,-1.12);
				\coordinate (D) at (0,-.30);
				\coordinate (E) at (-.39,-.075);
				\coordinate (F) at (.39,-.075);
				\coordinate (G) at (0,-.75);
				\draw (A) -- (B) -- (C) -- (A);
				\draw (A) -- (D) -- (B);
				\draw (D) -- (C);
				\draw (A) -- (E) -- (B);
				\draw (E) -- (D);
				\draw (A) -- (F) -- (C);
				\draw (F) -- (D);
				\draw (B) -- (G) -- (C);
				\draw (G) -- (D);
				\foreach \v in {A,B,C,D,E,F,G} \fill (\v) circle[radius=\GraphDot];
				\node at (0,-1.68) {$G_{7,1 }$};
			\end{scope}
			
			% G_7,2 : Same layout with AD removed
			\begin{scope}[shift={(0,-12.09)}]
				\coordinate (A) at (0,1.34);
				\coordinate (B) at (-1.42,-1.12);
				\coordinate (C) at (1.42,-1.12);
				\coordinate (D) at (0,-.30);
				\coordinate (E) at (-.39,-.075);
				\coordinate (F) at (.39,-.075);
				\coordinate (G) at (0,-.75);
				\draw (A) -- (B) -- (C) -- (A);
				\draw (B) -- (D) -- (C);
				\draw (A) -- (E) -- (B);
				\draw (E) -- (D);
				\draw (A) -- (F) -- (C);
				\draw (F) -- (D);
				\draw (B) -- (G) -- (C);
				\draw (G) -- (D);
				\foreach \v in {A,B,C,D,E,F,G} \fill (\v) circle[radius=\GraphDot];
				\node at (0,-1.68) {$G_{7,2 }$};
			\end{scope}
			
			% G_7,3 : Octahedron with a subdivided face
			\begin{scope}[shift={(4.1,-12.09)}]
				\coordinate (A) at (0,1.34);
				\coordinate (B) at (-1.42,-1.12);
				\coordinate (C) at (1.42,-1.12);
				\coordinate (D) at (-.407,-.065);
				\coordinate (E) at (.407,-.065);
				\coordinate (F) at (0,-.77);
				\coordinate (G) at (0,-.30);
				\draw (A) -- (B) -- (C) -- (A);
				\draw (D) -- (E) -- (F) -- (D);
				\draw (D) -- (A) -- (E);
				\draw (B) -- (D);
				\draw (B) -- (F);
				\draw (C) -- (E);
				\draw (C) -- (F);
				\draw (D) -- (G) -- (E);
				\draw (G) -- (F);
				\foreach \v in {A,B,C,D,E,F,G} \fill (\v) circle[radius=\GraphDot];
				\node at (0,-1.68) {$G_{7,3 }$};
			\end{scope}
			
			% G_8,1 : All four faces, including the exterior
			\begin{scope}[shift={(8.2,-12.09)}]
				\coordinate (A) at (0,.88);
				\coordinate (B) at (-1.20,-1.20);
				\coordinate (C) at (1.20,-1.20);
				\coordinate (D) at (0,-.50);
				\coordinate (E) at (-.34,-.304);
				\coordinate (F) at (.34,-.304);
				\coordinate (G) at (0,-.892);
				\coordinate (H) at (0,1.45);
				\draw (A) -- (B) -- (C) -- (A);
				\draw (A) -- (D) -- (B);
				\draw (D) -- (C);
				\draw (A) -- (E) -- (B);
				\draw (E) -- (D);
				\draw (A) -- (F) -- (C);
				\draw (F) -- (D);
				\draw (B) -- (G) -- (C);
				\draw (G) -- (D);
				\draw (A) -- (H);
				\draw (B) -- (H) -- (C);
				\foreach \v in {A,B,C,D,E,F,G,H} \fill (\v) circle[radius=\GraphDot];
				\node at (0,-1.68) {$G_{8,1 }$};
			\end{scope}
		\end{tikzpicture}%
			\caption{The twelve planar graphs in $\wtd$ with minimum degree at least three, up to isomorphism. The labels correspond to Table~\ref{tab:graphs}.}
			\label{fig:all-graphs}
		\end{figure}

	\begin{proof}[Proof of Theorem~\ref{thm:classification}]
		We describe the two searches and the tests used to compare their results.
		
		\smallskip
		\noindent\textbf{1.\ Generation of sphere triangulations.}
		Starting from the four triangular faces of $K_4$, \texttt{verify\_offline.py} iteratively expands each triangulation of order $n\in\{4,5,6,7\}$ to order $n+1$.
		For a set $P$ of $r\in\{1,2,3\}$ triangular faces, let $V(P)$ be the union of their vertex sets and let $B_P$ be the graph on $V(P)$ consisting of all edges incident with exactly one face of $P$.
		The script accepts $P$ as a replaceable patch precisely when every face in $P$ shares an edge with another face in $P$ (for $r>1$) and
		\[
		|V(P)|=r+2,\quad \deg_{B_P}(u)=2\quad\text{for all }u\in V(P).
		\]
		Every triangulated disk of $r\in\{1,2,3\}$ faces with no interior vertices satisfies these conditions.
		Conversely, for $r=1$ we have a triangle, and for $r=2$ we have two triangles sharing an edge.
		Suppose $r=3$. Then $B_P$ is a simple $2$-regular graph on five vertices, so $B_P\cong C_5$.
		The three triangles have nine edge incidences, five on the boundary. Thus they share exactly two edges.
		The end triangles attach to distinct edges of the middle triangle, and their third vertices are distinct since $|V(P)|=5$. Hence the three faces triangulate a pentagon.
			
		The script replaces each such disk as in Proposition~\ref{lem:triangulations}.
		At each order we keep one copy of each face set up to relabeling, using the test in step~4.
		For orders $4$ through $8$, we obtain $1,1,2,5,14$ triangulations, respectively.
		
		\smallskip
		\noindent\textbf{2.\ Spanning subgraphs and pruning.}
		For each triangulation $T$, the script considers the edges in a fixed order and branches on whether to keep or delete each edge. It skips a deletion if it would lower a degree below three. If a spanning subgraph $G$ of $T$ has $\delta(G)\ge 3$, every intermediate graph on the branch that deletes exactly $E(T)\setminus E(G)$ contains $G$ and therefore has minimum degree at least three. Thus the search reaches every eligible graph. When the script encounters the same labeled graph again, it skips the isomorphism test but continues the search, since the remaining edges available for deletion may differ.
		
		\smallskip
		\noindent\textbf{3.\ Recognition of $\wtd$.}
		Write $\mathcal{D}(G)$ for the family of total dominating sets of $G$, and let $\mathcal{P}(G)=\{S\in\mathcal{D}(G):|S|=2\}$.
		The offline script tests
		\[
		G\in\wtd
		\Longleftrightarrow
		\mathcal{P}(G)\ne\emptyset \ \text{ and }\
		(\forall S\in\mathcal{D}(G))(\exists Q\in\mathcal{P}(G))\ Q\subseteq S.
		\]
		Every total dominating set contains a minimal one. If $G\in\wtd$, this minimal set belongs to $\mathcal P(G)$.
		Conversely, apply the condition on the right to a minimal total dominating set $S$. Minimality forces $S=Q$, so $|S|=2$.
		
		\smallskip
		\noindent{\textbf{4.\ Isomorphism testing.}}
		To identify graphs up to isomorphism, \texttt{verify\_offline.py} partitions $V(G)$ by the isomorphism invariant
		\[
		I_G(v)=\bigl(\deg_G(v),\,\operatorname{sort}(\deg_G(u):u\in N_G(v))\bigr)
		\]
		and orders the resulting vertex classes lexicographically.
		Let $c(G)$ be the lexicographically smallest tuple of neighborhood bit masks over all vertex orderings respecting this ordered partition.
		Any isomorphism maps each admissible ordering to an admissible ordering with the same encoding, whereas equal encodings yield an explicit isomorphism by matching positions.
		Hence $c(G)=c(H)$ if and only if $G\cong H$.
		For triangulations, we minimize the sorted list of faces over the same orderings, sorting the three labels within each face first. Two lists agree exactly when a vertex bijection carries one face set onto the other.
		
		\smallskip
		\noindent\textbf{5.\ Independent check.}
		The script \texttt{verify\_vertices.py} starts with one vertex.
		For each new vertex it tries all nonempty neighborhoods allowed by the planar edge bound.
		It tests planarity with NetworkX and keeps one graph per nauty certificate.
		This generates all connected planar graphs through order eight, since deleting a leaf of a spanning tree leaves a connected graph.

		For graphs of minimum degree at least three, we compute the minimal sets meeting all open neighborhoods.
		We start with the family $\{\emptyset\}$ and process one neighborhood at a time.
		For each new neighborhood, we keep the sets that meet it and extend each remaining set by one vertex of the neighborhood in all possible ways.
		We then discard strict supersets.
		This gives all minimal sets at each step, since each contains a minimal set for the previous step.
		The final sets are precisely the minimal total dominating sets, so we check that each has size two.

		For orders $4$ through $8$, the two searches find $1,2,9,46,385$ connected planar graphs of minimum degree at least three, respectively, up to isomorphism.
		At order eight, the first search also finds $2K_4$, the only disconnected graph among its $386$ candidates.
			
		Both searches give $1,2,5,3,1$ isomorphism classes in $\wtd$ at orders $4,5,6,7,8$, respectively (Table~\ref{tab:counts}).
		We matched both lists to Table~\ref{tab:graphs} by adjacency-preserving bijections.
		Table~\ref{tab:graphs} lists one representative of each class, and Figure~\ref{fig:all-graphs} shows the corresponding drawings.
		This proves~(1). Since $G_*$ has order $8$ and satisfies the hypotheses, the single class of order $8$ contains $G_*$. This proves~(2).
	\end{proof}
	
	\begin{table}[htbp]
		\centering
		\begin{tabular}{cccc}
			\toprule
			Order & Connected planar graphs & Minimum degree $\ge 3$ & $\delta\ge 3$ and $G\in\wtd$ \\
			\midrule
			4 & 6 & 1 & 1 \\
			5 & 20 & 2 & 2 \\
			6 & 99 & 9 & 5 \\
			7 & 646 & 46 & 3 \\
			8 & 5974 & 385 & 1 \\
			\bottomrule
		\end{tabular}
		\caption{Counts of nonisomorphic connected planar graphs by order and degree condition. The totals in the second column agree with McKay's catalogue~\cite{McKay}.}
		\label{tab:counts}
	\end{table}
	
	\begin{table}[htbp]
		\centering
		\begin{tabular}{llrl}
			\toprule
			Graph & graph6 representative & Edges & Degree sequence \\
			\midrule
			$G_{4,1}$ & \verb|C~|     & 6  & $3,3,3,3$ \\
			$G_{5,1}$ & \verb|D]{|    & 8  & $3,3,3,3,4$ \\
				$G_{5,2}$ & \verb|D^{|    & 9  & $3,3,4,4,4$ \\
					$G_{6,1}$ & \verb|EL~w|   & 12 & $3,3,4,4,5,5$ \\
					$G_{6,2}$ & \verb|E]]w|   & 11 & $3,3,4,4,4,4$ \\
					$G_{6,3}$ & \verb|E]~o|   & 12 & $4,4,4,4,4,4$ \\
					$G_{6,4}$ & \verb|Ebnw|   & 11 & $3,3,3,4,4,5$ \\
					$G_{6,5}$ & \verb|Ek]w|   & 10 & $3,3,3,3,4,4$ \\
					$G_{7,1}$ & \verb|FBn^w|  & 15 & $3,3,3,5,5,5,6$ \\
					$G_{7,2}$ & \verb+FEx|w+  & 14 & $3,3,3,4,5,5,5$ \\
					$G_{7,3}$ & \verb|FJn^W|  & 15 & $3,4,4,4,5,5,5$ \\
					$G_{8,1}$ & \verb|G?]}~[| & 18 & $3,3,3,3,6,6,6,6$ \\
				\bottomrule
			\end{tabular}
			\caption{The $12$ isomorphism classes of planar graphs $G\in\wtd$ with $\delta(G)\ge 3$.
				The first index in $G_{n,i}$ denotes the order, degree sequences are listed in nondecreasing order, and the labels match Figure~\ref{fig:all-graphs}.}
			\label{tab:graphs}
		\end{table}
		
		\subsection*{Reproducibility and supplementary material}
		
		The file \texttt{representatives.g6} lists the twelve graphs in the order of Table~\ref{tab:graphs}.
		The supplement includes both scripts, their outputs, the vertex bijections, and a structural proof of Theorem~\ref{thm:classification}.
		The first script uses only the Python standard library. The second uses NetworkX and pynauty.
		The file \texttt{README.txt} gives the software versions and commands for both searches.

		As an additional check, we used \texttt{verify\_vertices.py} to generate all $3\,898$ connected planar graphs of order $9$ and minimum degree at least $3$, up to isomorphism.
		None satisfies $\cover\ge 3$, in agreement with Proposition~\ref{prop:planar}.
		
		\section*{ORCID iDs}
		
		Zixuan Wang https://orcid.org/0009-0002-9556-1478\\		
		Wei Yao  \hskip 8.7mm https://orcid.org/0000-0003-3320-7609

		\clearpage
		\section*{Appendix. Graphs in Table~\ref{tab:graphs}}
	\end{document}